\documentclass[preprint,11pt]{elsarticle}
\usepackage[T1]{fontenc}
\usepackage{fullpage}
\usepackage{hyperref}
\usepackage{amssymb}
\usepackage{amsthm,bm,mathtools}
\usepackage{lineno}
\usepackage{mathrsfs}
\usepackage{amsmath}
\usepackage{color}
\usepackage{xcolor}%
\hypersetup{colorlinks=true,linkcolor=blue!55!black,urlcolor=blue!55!black}
\newtheorem{thm}{Theorem}[section]
\newtheorem{lem}[thm]{Lemma}
\newtheorem{coro}[thm]{Corollary}
\newtheorem{prop}[thm]{Proposition}

\newtheorem*{mainthm}{Main theorem}
\theoremstyle{definition}
\newtheorem{defi}[thm]{Definition}
\newtheorem{exm}[thm]{Example}

\numberwithin{equation}{section}
\newcommand{\R}{\mathbb R}
\newcommand{\T}{\mathcal T}
\newcommand{\E}{\mathcal E}

\DeclareMathOperator{\diag}{diag}
\makeatletter

\allowdisplaybreaks[4]
\begin{document}
\begin{frontmatter}
%----------------------------------------------
\title{Dual Chow polynomials of totally nonnegative matrices and posets}
%----------------------------------------------

\author{Qiqi Xiao\corref{cor1}}
\ead{xiaoqqcs@hotmail.com}
\cortext[cor1]{Corresponding author}

\address{School of Mathematical Sciences, Dalian University of Technology, Dalian 116024, P.R. China}
%----------------------------------------------
\begin{abstract}
Let $P$ be a finite bounded weakly ranked poset of positive rank.
We prove that if either $P$ or its order dual is weakly rank-uniform with a totally nonnegative rank matrix, 
then the dual Chow polynomial of $P$ and its dual right augmented Chow polynomial are real-rooted.
Moreover, the dual Chow polynomial interlaces
the dual right augmented Chow polynomial.
As immediate applications, we obtain the real-rootedness of the dual Chow and dual right augmented Chow polynomials of a class of posets including the lattices of flats of perfect matroid designs, the face lattices of cubical polytopes, and Dowling lattices.
\end{abstract}
%----------------------------------------------
%----------------------------------------------
\end{frontmatter}
%==============================================	
\section{Introduction}\label{sec:introduction}
%==============================================	
 The Chow and augmented Chow polynomials of a loopless matroid are the
Hilbert--Poincar\'e series of its Chow ring and augmented Chow ring,
respectively. 
The Chow ring of an atomic lattice was introduced by
Feichtner and Yuzvinsky~\cite{FY}.
The hard Lefschetz theorem for the Chow ring~\cite{AHK}
and its augmented counterpart~\cite{BHM} imply that the coefficients
of each of these polynomials form a symmetric and unimodal sequence. 
Ferroni, Matherne, and Vecchi~\cite{FMV} extended the definition of Chow polynomials to arbitrary bounded posets within the framework of kernels in incidence algebras. 
Recent work treats real-rootedness for several classes of posets~\cite{BV26,BV,HS26} and Chow polynomials of rank-uniform labeled posets~\cite{CFL25}. 

More recently, Caiolo, Ferroni, and Hoster~\cite{CFH} introduced dual Chow functions by replacing a kernel with its sign-twisted reverse. 
Applied to the characteristic kernel of a bounded weakly ranked poset $P$, their
construction yields the dual Chow polynomial $H_P^*(x)$ and the dual right augmented Chow polynomial $F_P^*(x)$. 
They proved that both
polynomials are real-rooted for the lattices of flats of uniform
matroids. 
They conjectured~\cite[Conjecture~7.3]{CFH}
that $H_P^*(x)$ has only nonpositive real zeros
whenever $P$ is the lattice of flats of a matroid. They further
conjectured that the same holds for $F_P^*(x)$ and that
$H_P^*(x)$ interlaces $F_P^*(x)$. 
Liu, Wang, and Xiao~\cite{LWX} established these assertions for paving matroids.
Br\"and\'en and Vecchi \cite{BV} developed a systematic approach to the study of zeros of Chow polynomials for a class of posets called TN-posets.
This includes affine and projective geometries, perfect matroid designs, dual partition lattices and dual Dowling lattices.
Motivated by their work, we investigate the real-rootedness
and interlacing properties of dual Chow polynomials and dual
right augmented Chow polynomials of TN-posets.
\begin{mainthm}[Theorem~\ref{pos:main}]
Let $P$ be a finite bounded weakly ranked poset of positive rank.
Suppose that $P$ or its order dual is a TN-poset.
Then $H_P^*$ and $F_P^*$ are real-rooted and have nonnegative coefficients.
Moreover, $H_P^*(x)$ interlace $F_P^*(x)$.
\end{mainthm}
In particular, the main theorem applies to lattices of flats
of perfect matroid designs, face lattices of simplicial and
cubical polytopes, and Dowling lattices~\cite{BL25,BL24}.

The paper is organized as follows. In Section~\ref{sec:preliminaries},
we review the necessary background on incidence algebras, interlacing, and matrix Chow polynomials.
In Section~\ref{sec:matrix}, 
we introduce dual matrix Chow polynomials and establish their real-rootedness and interlacing properties.
In Section~\ref{sec:posets}, 
we prove our main result. 
In Section~\ref{sec:applications}, 
we apply our results to some TN-posets.

%====================================================
\section{Preliminaries}
\label{sec:preliminaries}
%====================================================
In this section, we introduce the notation and terminology concerning incidence algebras and matrix Chow polynomials, recall the basic properties of Chow polynomials, and collect several results on interlacing polynomials that will be used in our proofs.
%====================================================
\subsection{Incidence algebras and dual Chow functions}

%====================================================
For terminology and notation concerning posets and their incidence algebras, we follow Stanley~\cite{Stanley}.
Throughout this paper, all posets are assumed to be locally finite.
For a poset $P$, let $\operatorname{Int}(P)$ denote the set of all closed intervals of $P$.
A \emph{weak rank function} on $P$ is a map
\begin{equation*}
\rho:\operatorname{Int}(P)\longrightarrow\mathbb{Z}_{\geq0}
\end{equation*}
such that $\rho(s,t)>0$ whenever $s<t$, and $\rho(s,t)=\rho(s,w)+\rho(w,t)$ for all $s\leq w\leq t$.
In particular, $\rho(s,s)=0$ for every $s\in P$.
A poset $P$ equipped with a weak rank function $\rho$ is called a \emph{weakly ranked poset}.
If $P$ is bounded, we denote its minimum and maximum elements by $\hat{0}$ and $\hat{1}$, respectively, and call $n=\rho(\hat{0},\hat{1})$ the rank of $P$.
For any $s\in P$, we write $\rho(s)=\rho(\hat{0},s)$.
It follows that $\rho(s,t)=\rho(t)-\rho(s)$ for all $s\leq t$.
%Note that $\rho(s,t)$ need not equal one whenever $t$ covers $s$.

Let $I(P;\R[x])$ denote the \emph{incidence algebra} of $P$ over the polynomial ring $\R[x]$.
An element $a\in I(P;\R[x])$ assigns a polynomial $a_{st}(x)\in\R[x]$ to each interval $[s,t]$ of $P$.
We often write $a_{st}$ for $a_{st}(x)$ when no confusion can arise.
Addition and scalar multiplication are defined pointwise, while multiplication is given by convolution
\begin{equation*}
(ab)_{st}=\sum_{s\leq w\leq t}a_{sw}b_{wt}.
\end{equation*}
The identity element of $I(P;\R[x])$ is denoted by $\delta$, where
\begin{equation*}
\delta_{st}=
\begin{cases}
1, & \text{if }s=t,\\
0, & \text{if }s<t.
\end{cases}
\end{equation*}
An element $a\in I(P;\R[x])$ is invertible if and only if $a_{ss}\in\R\setminus\{0\}$ for every $s\in P$.
The \emph{zeta function} $\zeta$ is defined by $\zeta_{st}=1$ for all $s\leq t$, and its convolution inverse $\mu=\zeta^{-1}$ is called the \emph{M\"obius function} of $P$.

Given a weakly ranked poset $(P,\rho)$, the elements $a\in I(P;\R[x])$ satisfying $\deg a_{st}\leq\rho(s,t)$ for $s\le t$ form an $\R$-subalgebra of $I(P;\R[x])$.
Moreover, if such an element $a$ is invertible in $I(P;\R[x])$, then its inverse satisfies the same degree bound.
For any such element $a$, we define its \emph{reversal} $\mathcal I(a)$ and its \emph{sign twist} $\varepsilon(a)$ by
\begin{equation*}
\mathcal I(a)_{st}(x)=x^{\rho(s,t)}a_{st}(x^{-1}),
\qquad
\varepsilon(a)_{st}(x)=(-1)^{\rho(s,t)}a_{st}(x).
\end{equation*}
By the additivity of $\rho$, both $\mathcal I$ and $\varepsilon$ are involutive $\R$-algebra automorphisms of this subalgebra and satisfy
\begin{equation*}
\mathcal I(ab)=\mathcal I(a)\mathcal I(b),
\qquad
\varepsilon(ab)=\varepsilon(a)\varepsilon(b),
\qquad
\mathcal I\circ\varepsilon=\varepsilon\circ\mathcal I.
\end{equation*}
Consequently, for any invertible element $a$ in this subalgebra, we have
\begin{equation*}
\mathcal I(a^{-1})=\mathcal I(a)^{-1},
\qquad
\varepsilon(a^{-1})=\varepsilon(a)^{-1}.
\end{equation*}

An element $\kappa\in I(P;\R[x])$ is called a~\emph{$(P,\rho)$-kernel}, or simply a~\emph{kernel}, if $\kappa_{ss}=1$ for every $s\in P$, $\deg\kappa_{st}\leq\rho(s,t)$ for all $s\leq t$, and $\mathcal I(\kappa)=\kappa^{-1}$.
Associated with each kernel $\kappa$ are two uniquely determined elements $g,f\in I(P;\R[x])$, called the \emph{left and right Kazhdan--Lusztig--Stanley (KLS) functions}, respectively, satisfying the following conditions:
\begin{enumerate}
\item[(i)] $g_{ss}=f_{ss}=1$ for every $s\in P$,
\item[(ii)] $\deg g_{st},\deg f_{st}<\rho(s,t)/2$ whenever $s<t$,
\item[(iii)] $\mathcal I(g)=g\kappa$ and $\mathcal I(f)=\kappa f$.
\end{enumerate}
For the existence and uniqueness of these functions, see~\cite{Pro18,Sta92}.

Let $g\in I(P;\R)$ with $g_{ss}=1$ for all $s\in P$. 
Then
\begin{equation}\label{pre:scalar-kernel}
	\kappa=g^{-1}\mathcal I(g)
\end{equation}
is a kernel with left KLS function $g$.
Following Ferroni, Matherne and Vecchi~\cite{FMV}, the \emph{Chow function}, the \emph{right augmented Chow function}, and the \emph{left augmented Chow function} associated with a kernel $\kappa$ are defined, respectively, by
\begin{equation}\label{pre:chow-definition}
H_\kappa=(1-x)(\kappa-x\delta)^{-1},
\qquad
F_\kappa=H_\kappa\mathcal I(f),
\qquad
G_\kappa=\mathcal I(g)H_\kappa.
\end{equation}
The following symmetry properties of the Chow function and the augmented Chow functions were established in~\cite{FMV},
\begin{equation}\label{pre:reversals}
\mathcal I(H_\kappa)=xH_\kappa+(1-x)\delta,
\qquad
\mathcal I(F_\kappa)=F_\kappa,
\qquad
\mathcal I(G_\kappa)=G_\kappa.
\end{equation}

Following Caiolo, Ferroni, and Hoster~\cite{CFH}, the \emph{dual kernel} of $\kappa$ is defined by
\begin{equation*}
\kappa^\dagger
=\varepsilon(\mathcal I(\kappa))
=\varepsilon(\kappa^{-1}),
\end{equation*}
which is again a kernel.
The \emph{dual Chow function} and the \emph{dual right augmented Chow function} associated with $\kappa$ are defined, respectively, by
\begin{equation*}
H_\kappa^*=H_{\kappa^\dagger},
\qquad
F_\kappa^*=F_{\kappa^\dagger}.
\end{equation*}

An important example of a kernel is the \emph{characteristic kernel} $\chi=\zeta^{-1}\mathcal I(\zeta)$.
By~\eqref{pre:scalar-kernel}, its left KLS function is the zeta function $\zeta$.
For a bounded weakly ranked poset $P$, the \emph{dual Chow polynomial} $H_P^*(x)$ and the \emph{dual right augmented Chow polynomial} $F_P^*(x)$ are defined, respectively, by
\begin{equation*}
H_P^*(x)=(H_\chi^*)_{\hat{0}\hat{1}}(x),
\qquad
F_P^*(x)=(F_\chi^*)_{\hat{0}\hat{1}}(x).
\end{equation*}

%==================================================
\subsection{Matrix Chow polynomials and interlacing properties}
%==================================================
In this subsection, we recall some basic properties of interlacing
and $\gamma$-positivity, as well as several results on the Chow
polynomials of totally nonnegative matrices.

A real matrix is called~\emph{totally nonnegative} (TN for short) if all its minors are nonnegative.
For an infinite matrix, we require that all its finite minors be nonnegative.
Let $R=(r_{ij})_{0\leq i,j\le N}$ be a unit lower triangular matrix. 
Consider the chain $C_N=\{0<\cdots<N\}$ with rank function $\rho(i,j)=j-i$, and define $g_R\in I(C_N;\R)$ by
\begin{equation*}
(g_R)_{ij}=r_{j,i}\quad \text{for} \ i\le j.
\end{equation*}
By~\eqref{pre:scalar-kernel}, $\kappa_R=g_R^{-1}\mathcal I(g_R)$ is a $(C_N,\rho)$-kernel with left KLS function $g_R$.
Following Br\"and\'en and Vecchi~\cite{BV}, we set
\begin{equation*}
H_R=H_{\kappa_R},\qquad
G_R=\mathcal I(g_R)H_R,\qquad
A_R=G_Rg_R^{-1}.
\end{equation*}
For $0\leq n\leq N$, the polynomials
\begin{equation*}
H_n[R]=(H_R)_{0n},\qquad
G_n[R]=(G_R)_{0n},\qquad
A_n[R]=(A_R)_{0n}
\end{equation*}
are called the \emph{matrix Chow polynomial}, the \emph{augmented matrix Chow polynomial}, and the \emph{Chow--Eulerian polynomial} associated with $R$, respectively.
In particular, $H_0[R]=G_0[R]=A_0[R]=1$.
By~\eqref{pre:reversals} and the definition of $A_R$, we have
\begin{equation*}
	\mathcal I(G_R)=G_R,
	\qquad
	G_R=A_Rg_R.
\end{equation*}
Since $g_R\in I(C_N;\R)$, we have $\mathcal I(g_R)(0)=\delta$, and hence
\begin{equation*}
	\kappa_R(0)=g_R^{-1},
	\qquad
	H_R(0)=G_R(0)=g_R.
\end{equation*}
It follows that $A_R(0)=\delta$.
In particular, $A_n[R]$ is divisible by $x$ for all $n\geq1$.

Let $f,g\in \mathbb{R}[x]$ be two real-rooted polynomials with positive leading coefficients. 
Following Br{\"a}nd{\'e}n~\cite{Bra15}, we say that $f$ is an \emph{interleaver} of $g$ (written $f \preceq g$) if
\begin{equation*}
\cdots \le r_2(f) \le r_2(g)\le r_1(f)\le r_1(g),
\end{equation*}
where $r_i(f)$ and $r_i(g)$ are the zeros of $f$ and $g$ in non-increasing order, respectively. 
For notational convenience, let $0 \preceq 0$, $0 \preceq h$ and $h \preceq 0$, where $h$ is any real-rooted polynomial with positive leading coefficient. 
We shall repeatedly use the following elementary properties
of interlacing polynomials, which follow directly from the
definition of interlacing (see also \cite[Section 3]{Wan92}).

\begin{lem}\label{pre:interlacing}
Let $p,q\in\mathbb{R}[x]$ be real-rooted polynomials with positive
leading coefficients. Then
\begin{enumerate}
\item[(i)] If every zero of both $p$ and $q$ is at most $\alpha$, then
\begin{equation*}
p\preceq q\quad\Longleftrightarrow\quad q\preceq(x-\alpha)p.
\end{equation*}
\item[(ii)] If $h$ is a nonzero real-rooted polynomial with positive leading coefficient, then
\begin{equation*}
hp\preceq hq\quad\Longleftrightarrow\quad p\preceq q.
\end{equation*}
\end{enumerate}
\end{lem}

Next we will recall the notions of symmetry and $\gamma$-positivity.
For a survey on $\gamma$-positivity in combinatorics and geometry, see Athanasiadis~\cite{Ath18}.
Let $d$ be a nonnegative integer.
A polynomial $f(x)=\sum_{i}a_ix^i$ is said to be \emph{symmetric with center of symmetry $d/2$} if $a_i=a_{d-i}$ for every $i\in\mathbb Z$, where $a_i=0$ for negative values of $i$.
Equivalently, $x^df(x^{-1})=f(x)$.
A symmetric polynomial with center of symmetry $d/2$ admits a unique expansion of the form
\begin{equation*}
f(x)=
\sum_{i=0}^{\lfloor d/2\rfloor}
\gamma_i x^i(1+x)^{d-2i},
\end{equation*}
called its \emph{$\gamma$-expansion}.
The polynomial $f(x)$ is said to be \emph{$\gamma$-positive} if $\gamma_i\ge 0$ for every $i$.
We call $\gamma(f;u)=\sum_{i=0}^{\lfloor d/2\rfloor}\gamma_iu^i$ the associated \emph{$\gamma$-polynomial}.

We use the following results of Brändén and Vecchi; see~\cite[Theorems 4.18 and 4.19]{BV}.

\begin{lem}[\cite{BV}]\label{pre:bv}
Let $R$ be a unit lower triangular TN matrix.
Then the polynomials $H_n[R]$, $G_n[R]$, and $A_n[R]$ are real-rooted and have nonnegative coefficients.
Moreover,
\begin{equation*}
G_n[R]\preceq A_n[R],
\qquad
H_n[R]\preceq H_{n+1}[R],
\qquad
G_n[R]\preceq G_{n+1}[R],
\qquad
A_n[R]\preceq A_{n+1}[R].
\end{equation*}
\end{lem}
%======================================
\section{Duality and interlacing for matrices}
\label{sec:matrix}
%======================================
In this section, following the approach of Br\"and\'en and
Vecchi~\cite{BV}, we introduce the dual Chow and dual right
augmented Chow polynomials of matrices.
We then establish their real-rootedness and interlacing
properties for totally nonnegative matrices.

Let $R=(r_{i,j})_{0\le i,j\le N}$ be unit lower triangular. 
On the chain $C_N=\{0<1<\cdots<N\}$, with $\rho(i,j)=j-i$, define
\begin{equation*}
(g_R)_{ij}=r_{j,i}\quad \text{for} \ i\le j.
\end{equation*}
Thus $g_R$ is a scalar incidence function with $g_{ii}=1$. 
It is not hard to check that $g_R$ is the left KLS function of the kernel $\kappa_R=g_R^{-1}\mathcal I(g_R)$.

\begin{defi}\label{mat:definition}
The \emph{dual Chow polynomial} $H_n^*[R]$ and the \emph{dual right augmented Chow polynomial} $F_n^*[R]$ of matrix $R$ are the $(0,n)$ entries of the Chow function and the right augmented Chow function of
\begin{equation*}
\kappa_R^\dagger=\varepsilon(\mathcal I(\kappa_R)).
\end{equation*}
In particular, $H_0^*[R]=F_0^*[R]=1$.
\end{defi}

\begin{exm}
Let $R=(r_{i,j})_{i,j\geq 0}$ be the unit lower triangular matrix defined by $r_{i,j}=1$ for $i\geq j$ and $r_{i,j}=0$ otherwise.
That is,
\begin{equation*}
R=
\begin{pmatrix}
1 & 0 & 0 & 0 & \cdots\\
1 & 1 & 0 & 0 & \cdots\\
1 & 1 & 1 & 0 & \cdots\\
1 & 1 & 1 & 1 & \cdots\\
\vdots & \vdots & \vdots & \vdots & \ddots
\end{pmatrix}.
\end{equation*}
The associated scalar incidence function is given by $(g_R)_{ij}=1$ for all $i\leq j$. 
Its convolution inverse is
\begin{equation*}
(g_R^{-1})_{ij}=
\begin{cases}
1, & j=i,\\
-1, & j=i+1,\\
0, & j\geq i+2.
\end{cases}
\end{equation*}
Since $\mathcal{I}(g_R)_{ij}(x)=x^{j-i}$, the kernel $\kappa_R=g_R^{-1}\mathcal{I}(g_R)$ satisfies
\begin{equation*}
(\kappa_R)_{ij}(x)
=
\sum_{k=i}^{j}(g_R^{-1})_{ik}x^{j-k}
=
\begin{cases}
1, & j=i,\\
x^{j-i}-x^{j-i-1}, & j>i.
\end{cases}
\end{equation*}
By Definition~\ref{mat:definition}, the dual kernel is given by
\begin{equation*}
(\kappa_R^\dagger)_{ij}(x)
=
(-1)^{j-i}x^{j-i}(\kappa_R)_{ij}(x^{-1})
=
\begin{cases}
1, & j=i,\\
(-1)^{j-i}(1-x), & j>i.
\end{cases}
\end{equation*}

Let $H^*$ be the Chow function of $\kappa_R^\dagger$.
By definition, we have
\begin{equation*}
H^*=(1-x)(\kappa_R^\dagger-x\delta)^{-1}.
\end{equation*}
Since 
$
\left(
\frac{\kappa_R^\dagger-x\delta}{1-x}
\right)_{ij}
=(-1)^{j-i}
$, we can obtain that
\begin{equation*}
H^*_{ij}(x)=
\begin{cases}
1, & j=i \text{ or } j=i+1,\\
0, & j\geq i+2.
\end{cases}
\end{equation*}
Indeed, for $i<j$,
\begin{equation*}
\sum_{k=i}^{j}(-1)^{k-i}H^*_{kj}(x)
=
(-1)^{j-i-1}+(-1)^{j-i}
=0,
\end{equation*}
whereas for $i=j$ the sum is equal to $1$.

Moreover, by~\eqref{pre:reversals}, we have
\begin{equation*}
\kappa_R^\dagger H^*
=xH^*+(1-x)\delta
=\mathcal{I}(H^*).
\end{equation*}
Since $H^*_{ii}=1$ and
\begin{equation*}
\deg H^*_{ij}<\frac{j-i}{2}
\quad\text{for all }i<j,
\end{equation*}
the function $H^*$ is also the right KLS function
of $\kappa_R^\dagger$. Consequently, the dual right
augmented Chow function is given by
\begin{equation*}
F^*=H^*\mathcal{I}(H^*).
\end{equation*}
Then we have
\begin{equation*}
F^*_{ij}(x)
=\sum_{k=i}^{j}
H^*_{ik}(x)x^{j-k}H^*_{kj}(x)
=
\begin{cases}
1, & j=i,\\
1+x, & j=i+1,\\
x, & j=i+2,\\
0, & j\geq i+3.
\end{cases}
\end{equation*}

Taking the $(0,n)$ entries, we obtain
\begin{equation*}
H_n^*[R](x)=
\begin{cases}
1, & n=0,1,\\
0, & n\geq 2,
\end{cases}
\qquad
F_n^*[R](x)=
\begin{cases}
1, & n=0,\\
1+x, & n=1,\\
x, & n=2,\\
0, & n\geq 3.
\end{cases}
\end{equation*}
\end{exm}

We now establish relations between the dual (right augmented)
Chow polynomials of matrix and the (augmented) Chow polynomials
of matrix.

\begin{thm}\label{mat:duality}
Let $D=\diag((-1)^i)_{i=0}^N$ and $Q=DR^{-1}D$. 
For $1\le n\le N$, we have
\begin{equation*}
xH_n^*[R](x)=A_n[Q](x),
\quad F_n^*[R](x)=G_n[Q](x).
\end{equation*}
\end{thm}

\begin{proof}
Recall that $(g_R)_{ij}=r_{j,i}$ for $0\leq i\leq j\leq N$.
Define $q=\varepsilon(g_R^{-1})$. 
The entry $q_{ij}$ equals the $(j,i)$ entry of $Q$. 
Thus $q$ is exactly the scalar function associated with $Q$.

Since $\mathcal I$ and $\varepsilon$ preserve convolution and commute, we obtain
\begin{align*}
\kappa^\dagger
=\varepsilon\bigl(\mathcal I(g_R)^{-1}g_R\bigr)
=\mathcal I\bigl(\varepsilon(g_R^{-1})\bigr)\varepsilon(g_R)
=\mathcal I(q)q^{-1}.
\end{align*}
Here $q^{-1}=\varepsilon(g_R)$, because applying $\varepsilon$ to $g_R^{-1}g_R=\delta$ gives $q \varepsilon(g_R)=\delta$.
Multiplication by $q$ on the right gives $\kappa^\dagger q=\mathcal I(q)$. 
Moreover, $q_{i,i}=1$ and the other entries of $q$ are scalars, so its degree is less than $(j-i)/2$. 
Thus, $q$ is the right KLS function of $\kappa^\dagger$.

Moreover, when $q$ is regarded as a scalar left KLS function, its kernel is 
\begin{equation*}
\kappa_Q=q^{-1}\mathcal I(q).
\end{equation*}
Hence,
\begin{equation}\label{mat:conjugacy}
\kappa^\dagger
=\mathcal I(q)\kappa_Q\mathcal I(q)^{-1}.
\end{equation}
Denote the Chow, augmented Chow, and Chow--Eulerian functions of $q$ by $H_Q,G_Q,A_Q$, and denote the Chow function of $\kappa^\dagger$ by $H^*$. 

The element $x\delta$ commutes with every incidence function.
Subtracting it in~\eqref{mat:conjugacy}, taking inverses, and then multiplying by $1-x$ gives
\begin{equation*}
H^*=(1-x)(\kappa^\dagger-x\delta)^{-1}
=\mathcal I(q)H_Q\mathcal I(q)^{-1}.
\end{equation*}
The definition of right augmentation gives
\begin{equation*}
F^*=H^*\mathcal I(q)
=\mathcal I(q)H_Q=G_Q.
\end{equation*}
This proves the second assertion after taking the $(0,n)$ entry.
%The previous identities also give $H^*=G_Q\mathcal I(q)^{-1}$.
Apply $\mathcal I$ to $H^*=G_Q\mathcal{I}(q)^{-1}$ and using~\eqref{pre:reversals}, we obtain
\begin{equation*}
\mathcal I(H^*)=G_Qq^{-1}=A_Q.
\end{equation*}
On the other hand, the identity~\eqref{pre:reversals} gives
\begin{equation*}
A_Q=xH^*+(1-x)\delta.
\end{equation*}
Taking the $(0,n)$-entry with $n\ge1$ proves the first assertion.
This completes the proof.
\end{proof}

For $n\ge1$ and $S\subseteq[n-1]$, let
\begin{equation*}
m_R^{(n)}(S)=\det R[S\cup\{n\},\{0\}\cup S],
\end{equation*}
where row and column indices are increasing. 
% A complement $S^c$ of a subset of $[n-1]$ is always taken in $[n-1]$.
For $S\subseteq[n-1]$, write $S^c = [n-1]\setminus S$.
For a matrix of size $n+1$, let $J$ be the reversal permutation matrix and set $R^\vee=JR^{\mathsf T}J$. 
Thus $(R^\vee)_{i,j}=r_{n-j,n-i}$, so $R^\vee$ is again unit lower triangular.

To establish the real-rootedness of dual matrix Chow
polynomials, we recall the following elementary properties
of totally nonnegative matrices (see~\cite[pp.~4--6]{Pinkus10}).

\begin{lem}\label{mat:complement}
Let $R$ be a unit lower triangular matrix of size $n+1$, and put $Q=DR^{-1}D$, where $D=\diag(1,-1,\ldots,(-1)^n)$. 
Then we have
\begin{equation}\label{mat:complement-identity}
m_Q^{(n)}(S)=m_R^{(n)}(S^c),
\end{equation}
and
\begin{equation}\label{mat:reflected-minor}
m_{R^\vee}^{(n)}(n-S)=m_R^{(n)}(S),
\end{equation}
where $n-S=\{n-s: s\in S\}$.
Moreover, 
\begin{equation*}
Q\text{ is TN}\quad\Longleftrightarrow\quad
R\text{ is TN}\quad\Longleftrightarrow\quad
R^\vee\text{ is TN}.
\end{equation*}
\end{lem}

These formulas are recorded separately from the TN closure statement.
For an infinite matrix, the signed-inverse assertion holds on every finite leading block. 
Reflection is always taken on the particular finite block under consideration.

\begin{lem}\label{mat:reflection}
Fix $n\ge1$.
For every unit lower triangular matrix $M$ of size $n+1$, we have
\begin{equation*}
A_n[M]=xH_n[M^\vee],\qquad G_n[M]=G_n[M^\vee].
\end{equation*}
\end{lem}

\begin{proof}
For an incidence function $a$ on $C_n$, define $(\T a)_{ij}=a_{n-j,n-i}$.
Reindexing the convolution sum shows that
\begin{align*}
\T(ab)_{ij}
&=\sum_{k=n-j}^{n-i}a_{n-j,k}b_{k,n-i}\\
&=\sum_{\ell=i}^j(\T b)_{i\ell}(\T a)_{\ell j}
=(\T b\,\T a)_{ij}.
\end{align*}
Thus $\T$ reverses the order of multiplication.
It is straightforward to verify that
\begin{equation*}
\T(\delta)=\delta,\qquad
\T(\mathcal{I}(a))=\mathcal{I}(\T(a)),\qquad
\T(a^{-1})=(\T(a))^{-1}.
\end{equation*}

Let $g_{ij}=M_{j,i}$ and put $\widetilde g=Tg$.
The formula $(M^\vee)_{j,i}=M_{n-i,n-j}$ shows that $\widetilde g$ is the scalar function associated with $M^\vee$. 
Write
\begin{equation*}
\kappa=g^{-1}\mathcal I(g),\qquad
\widetilde\kappa=\widetilde g^{-1}\mathcal I(\widetilde g),
\end{equation*}
and let $H,\widetilde H$ be their Chow functions. 
Since $T$ reverses products, we have
\begin{equation*}
\T\kappa=\mathcal I(\widetilde g)\widetilde g^{-1}
=\widetilde g\,\widetilde\kappa\,\widetilde g^{-1}.
\end{equation*}
According to the definitions of $\T$ and $H$, we can obtain that
\begin{equation*}
\T H=\widetilde g\,\widetilde H\,\widetilde g^{-1}.
\end{equation*}
By~\eqref{pre:chow-definition} and~\eqref{pre:reversals}, we have
\begin{equation*}
\widetilde H\,\widetilde\kappa
=x\widetilde H+(1-x)\delta
=\mathcal I(\widetilde H).
\end{equation*}
Since $A=\mathcal I(g)Hg^{-1}$, so
\begin{equation*}
\T A
=\widetilde g^{-1}(\mathcal{T}H)\mathcal I(\widetilde g)
=\widetilde H\,\widetilde g^{-1}\mathcal I(\widetilde g)
=\widetilde H\,\widetilde\kappa
=\mathcal I(\widetilde H).
\end{equation*}
Similarly, from $G=\mathcal I(g)H$ and
$\widetilde G=\mathcal I(\widetilde g)\widetilde H$, we obtain
\begin{equation*}
\T G
=(\T H)\mathcal I(\widetilde g)
=\widetilde g\,\widetilde H\,\widetilde\kappa
=\widetilde g\,\mathcal I(\widetilde H)
=\mathcal I(\widetilde G)=\widetilde G.
\end{equation*}
Finally, by $(\T a)_{0n}=a_{0n}$, taking that entry in the last two computations gives $A_n[M]=xH_n[M^\vee]$ and $G_n[M]=G_n[M^\vee]$.
This completes the proof.
\end{proof}

The ordinary formulas of~\cite[Corollary~5.2]{BV} are
\begin{equation}\label{mat:ordinary-gamma}
\begin{aligned}
\gamma(H_n[M];u)
&=\sum_{\substack{S\subseteq[n-1]\text{ stable}\\1\notin S}}
m_M^{(n)}(S)u^{|S|},\\
\gamma(G_n[M];u)
&=\sum_{\substack{S\subseteq[n-1]\text{ stable}}}
m_M^{(n)}(S)u^{|S|}.
\end{aligned}
\end{equation}
Here a set is stable if it contains no consecutive integers. 
Reflection supplies the corresponding formula for $A_n[M]/x$. 
Indeed, $A_n[M]/x=H_n[M^\vee]$ by Lemma~\ref{mat:reflection}. 
If $T\subseteq[n-1]$ is stable and $1\notin T$, then $S=n-T$ is stable and $n-1\notin S$. 
Its cardinality is unchanged, and \eqref{mat:reflected-minor} gives $m_{M^\vee}^{(n)}(T)=m_M^{(n)}(S)$. 
Hence
\begin{equation}\label{mat:eulerian-gamma}
\gamma(A_n[M]/x;u)
=\sum_{\substack{S\subseteq[n-1]\text{ stable}\\n-1\notin S}}
m_M^{(n)}(S)u^{|S|}.
\end{equation}

\begin{coro}\label{mat:gamma-expansion}
Let $n\ge1$. 
For any unit lower triangular $R$ and $n\ge1$, we have
\begin{equation}\label{mat:dual-gamma}
\begin{aligned}
\gamma(H_n^*[R];u)
&=\sum_{\substack{S\subseteq[n-1]\text{ stable}\\n-1\notin S}}
m_R^{(n)}(S^c)u^{|S|},\\
\gamma(F_n^*[R];u)
&=\sum_{\substack{S\subseteq[n-1]\text{ stable}}}
m_R^{(n)}(S^c)u^{|S|}.
\end{aligned}
\end{equation}
In particular, both dual polynomials are $\gamma$-positive when $R$ is TN.
\end{coro}

\begin{proof}
Set $Q=DR^{-1}D$. 
By Theorem~\ref{mat:duality}, $H_n^*[R]=A_n[Q]/x$ and $F_n^*[R]=G_n[Q]$.
Use \eqref{mat:eulerian-gamma} for the first expression and the second formula of \eqref{mat:ordinary-gamma} for the second. 
In each summand, \eqref{mat:complement-identity} replaces $m_Q^{(n)}(S)$ by $m_R^{(n)}(S^c)$, giving precisely \eqref{mat:dual-gamma}.
Finally, for a TN matrix, any minor is nonnegative. 
Thus every $\gamma$-coefficient is nonnegative. 
\end{proof}

\begin{thm}\label{mat:main}
Let $R$ be a unit lower triangular TN matrix. 
For every $n\ge1$, $H_n^*[R]$ and $F_n^*[R]$ are real-rooted, and
\begin{equation*}
H_n^*[R]\preceq F_n^*[R].
\end{equation*}
For $1\le n<N$, we also have
\begin{equation*}
H_n^*[R]\preceq H_{n+1}^*[R],
\qquad
F_n^*[R]\preceq F_{n+1}^*[R].
\end{equation*}
\end{thm}

\begin{proof}
Let $Q=DR^{-1}D$. 
By Lemma~\ref{mat:complement}, we obtain that $Q$ is TN.
By Lemma\ref{pre:bv}, we have
\begin{equation}\label{mat:bv-transferred}
G_n[Q]\preceq A_n[Q],\qquad
G_n[Q]\preceq G_{n+1}[Q],\qquad
A_n[Q]\preceq A_{n+1}[Q].
\end{equation}
Theorem~\ref{mat:duality} identifies $F_n^*[R]=G_n[Q]$ and $xH_n^*[R]=A_n[Q]$.
So both dual polynomials are real-rooted.
Corollary~\ref{mat:gamma-expansion} proves their $\gamma$-positivity and hence their coefficientwise nonnegativity.
Therefore, all its real zeros are at most zero.

The first relation in \eqref{mat:bv-transferred} gives $F_n^*[R]\preceq xH_n^*[R]$.
By Lemma~\ref{pre:interlacing}(i), we have $H_n^*[R]\preceq F_n^*[R]$. 
The middle relation in \eqref{mat:bv-transferred} directly gives $F_n^*[R]\preceq F_{n+1}^*[R]$. 
The last one gives $xH_n^*[R]\preceq xH_{n+1}^*[R]$. 
By Lemma~\ref{pre:interlacing}(ii), we obtain that $H_n^*[R]\preceq H_{n+1}^*[R]$.
\end{proof}

The following result is due to Br\"and\'en and Vecchi~\cite[Corollary~6.3]{BV}; 
for the sake of completeness, we include a brief proof below.

\begin{lem}\label{mat:ordinary-pair}
Let $n\ge1$. 
For every unit lower triangular TN matrix $M$, we have
\begin{equation*}
H_n[M]\preceq G_n[M].
\end{equation*}
\end{lem}

\begin{proof}
Restrict $M$ to the first $n+1$ rows and columns and form $M^\vee$. 
By Lemma~\ref{mat:complement}, $M^\vee$ is TN.
Lemmas~\ref{pre:bv} and~\ref{mat:reflection} give
\begin{equation*}
G_n[M]=G_n[M^\vee]\preceq A_n[M^\vee]=xH_n[M].
\end{equation*}
The ordinary minor formulas \eqref{mat:ordinary-gamma} give nonnegative coefficients for $H_n[M]$ and $G_n[M]$.
We then obtain the assertion by Lemma~\ref{pre:interlacing}(i).
\end{proof}

%=================================================
\section{TN-posets and their order duals}
\label{sec:posets}
%=================================================
In this section, we study the real-rootedness of
dual Chow and dual right augmented Chow polynomials of TN-posets and dual TN-posets.

Let $P$ be a finite bounded weakly ranked poset of rank $n$, and write $\rho(y)=\rho(\hat0,y)$. 
We call $P$ \emph{weakly rank-uniform} if, for every $0\le j\le i\le n$, the number
\begin{equation*}
r_{i,j}=\bigl|\{z\le y:\rho(z)=j\}\bigr|
\end{equation*}
is independent of the choice of $y$ of rank $i$. 
The \emph{rank matrix} $R(P)=(r_{i,j})_{0\le i,j\le n}$ is lower triangular, with $r_{i,i}=r_{i,0}=1$. 
Following Br\"and\'en and Vecchi~\cite{BV}, we call $P$ a \emph{TN-poset} if it is weakly rank-uniform and $R(P)$ is TN. 
Its order dual has rank function $\rho^{\mathrm{op}}(y)=n-\rho(y)$. We call $P$ a \emph{dual TN-poset} if $P^{\mathrm{op}}$ is a TN-poset.

For $S=\{s_1<\cdots<s_\ell\}\subseteq[n-1]$, let
$\alpha_P(S)$ count the strict chains
\begin{equation*}
\hat0<z_1<\cdots<z_\ell<\hat1,
\end{equation*}
where $\rho(z_i)=s_i$ for all $1\le i\le\ell$.
Set $\alpha_P(\varnothing)=1$.
The~\emph{flag $h$-vector} of $P$ has entries 
\begin{equation*}
\beta_P(S)=\sum_{T\subseteq S}(-1)^{|S|-|T|}\alpha_P(T) \quad \text{for} \quad S\subseteq [n-1].
\end{equation*}

\begin{lem}\label{pos:flags}
If $P$ is weakly rank-uniform of rank $n\ge1$, then for any $S\subseteq[n-1]$, we have
\begin{equation*}
\beta_P(S)=m_{R(P)}^{(n)}(S).
\end{equation*}
\end{lem}

\begin{proof}
Set $R=R(P)$.
For $T=\{t_1<\cdots<t_{|T|}\}$, put $t_0=0$ and $t_{|T|+1}=n$.
Choose the elements of a chain successively downwards from $\hat1$.
There are $r_{n,t_{|T|}}$ choices for the element of rank $t_{|T|}$.
After that element has been chosen, there are $r_{t_{|T|},t_{{|T|}-1}}$ choices for the next element. 
Weak rank-uniformity ensures that this number is the same for every previous choice.
Continuing in this way, and using $r_{t_1,0}=1$, gives
\begin{equation}\label{pos:flag-product}
\alpha_P(T)=\prod_{i=0}^{|T|}r_{t_{i+1},t_i}.
\end{equation}
For $T=\varnothing$, the product consists of $r_{n,0}=1$.

We next prove the determinant identity needed to evaluate $m_R^{(n)}(S)$.  
For $0\le a<b\le n$ and $S\subseteq\{a+1,\ldots,b-1\}$, define
\begin{equation*}
D_{a,b}(S)=\det R[S\cup\{b\},\{a\}\cup S],
\end{equation*}
with both index sets in increasing order. 
We claim that
\begin{equation}\label{pos:hessenberg-expansion}
D_{a,b}(S)=
\sum_{T\subseteq S}(-1)^{|S|-|T|}
\prod_{i=0}^{|T|}r_{t_{i+1},t_i},
\end{equation}
where $T=\{t_1<\cdots<t_{|T|}\}$, $t_0=a$, and $t_{|T|+1}=b$.
We prove the claim by induction on $|S|$. 
If $S=\varnothing$, both sides of~\eqref{pos:hessenberg-expansion} are $r_{b,a}$. 
Suppose that $S\ne\varnothing$, put $s=\min S$, and set $S'=S\setminus\{s\}$. 
The first row of the selected submatrix is
\begin{equation*}
\begin{pmatrix}r_{sa}&1&0&\cdots&0\end{pmatrix}.
\end{equation*}
Expanding along this row therefore gives
\begin{equation}\label{pos:hessenberg-recursion}
D_{a,b}(S)=r_{s,a}D_{s,b}(S')-D_{a,b}(S').
\end{equation}
Apply the induction hypothesis to both determinants on the right.
In the first term, a subset $U\subseteq S'$ determines the subset $T=\{s\}\cup U$ of $S$. 
Multiplication by $r_{s,a}$ adds the first step $a<s$ to the product, and its sign is
\begin{equation*}
(-1)^{|S'|-|U|}=(-1)^{|S|-|T|}.
\end{equation*}
Consequently, the first term of~\eqref{pos:hessenberg-recursion} accounts for exactly the subsets $T\subseteq S$ containing $s$.
The second term in~\eqref{pos:hessenberg-recursion} 
accounts for the subsets that omit $s$.
Its minus sign changes $(-1)^{|S'|-|T|}$ to $(-1)^{|S|-|T|}$. 
Together the two terms account for every subset of $S$ once, proving \eqref{pos:hessenberg-expansion}.

Take $a=0$ and $b=n$ and use \eqref{pos:flag-product}. We obtain
\begin{align*}
m_R^{(n)}(S)
&=\sum_{T\subseteq S}(-1)^{|S|-|T|}
\prod_{i=0}^{|T|}r_{t_{i+1},t_i}\\
&=\sum_{T\subseteq S}(-1)^{|S|-|T|}\alpha_P(T)
=\beta_P(S).
\end{align*}
This completes the proof.
\end{proof}

\begin{prop}\label{pos:identification}
Let $P$ be a finite bounded weakly ranked poset of rank $n\ge1$.
If $P$ is weakly rank-uniform, put $Q(P)=DR(P)^{-1}D$. 
Then
\begin{equation}\label{pos:identification-equations}
H_P^*=H_n^*[R(P)]=A_n[Q(P)]/x,
\qquad
F_P^*=F_n^*[R(P)]=G_n[Q(P)].
\end{equation}
If $L=P^{\mathrm{op}}$ is weakly rank-uniform, put $Q(L)=DR(L)^{-1}D$. 
Then
\begin{equation}\label{pos:op-identification}
H_P^*=H_n[Q(L)],\qquad F_P^*=G_n[Q(L)].
\end{equation}
\end{prop}

\begin{proof}
Let $B$ be a finite bounded weakly ranked poset of rank $n$ and put $K=\mathbb R(x)$. 
Let $\mathscr U_B$ be the set of incidence functions $a\in I(B;K)$ such that, for every $0\le j\le i\le n$, the sum
\begin{equation*}
\sum_{\substack{z\le y\\\rho_B(z)=j}}a_{zy}
\end{equation*}
is independent of the choice of $y$ of rank $i$. 
For $a\in\mathscr U_B$, define
\begin{equation}\label{pos:rank-sum}
\Phi_B(a)_{ji}=
\sum_{\substack{z\le y\\\rho_B(z)=j}}a_{zy},
\qquad \rho_B(y)=i.
\end{equation}
Thus $\Phi_B(a)$ is an incidence function on the chain $C_n=\{0<\cdots<n\}$.

We verify the algebra properties before applying this construction to the characteristic kernel. 
For $a,b\in\mathscr U_B, \lambda,\eta\in K$, and $y$ of rank $i$, equation~\ref{pos:rank-sum} gives 
\begin{equation*}
\sum_{\substack{z\le y\\\rho_B(z)=j}}
(\lambda a+\eta b)_{zy}
=\lambda\Phi_B(a)_{ji}+\eta\Phi_B(b)_{ji}.
\end{equation*}
Thus $\mathscr U_B$ is a $K$-vector subspace and $\Phi_B$ is $K$-linear. 
Moreover,
\begin{equation*}
\sum_{\substack{z\le y\\\rho_B(z)=j}}\delta_{zy}
=\begin{cases}1,&j=i,\\0,&j<i.\end{cases}
\end{equation*}
Hence $\delta\in\mathscr U_B$ and $\Phi_B(\delta)=\delta$.

Fix an element $y$ with $\rho_B(y)=i$. 
Grouping the terms in the convolution sum by the rank $k$ of the intermediate element $w$ gives 
\begin{align*}
\sum_{\substack{z\le y\\\rho_B(z)=j}}(ab)_{zy}
&=\sum_{\substack{z\le y\\\rho_B(z)=j}}
\sum_{z\le w\le y}a_{zw}b_{wy}\\
&=\sum_{k=j}^{i}
\sum_{\substack{w\le y\\\rho_B(w)=k}}
\left(\sum_{\substack{z\le w\\\rho_B(z)=j}}a_{zw}\right)b_{wy}\\
&=\sum_{k=j}^{i}\Phi_B(a)_{jk}
\sum_{\substack{w\le y\\\rho_B(w)=k}}b_{wy}\\
&=\sum_{k=j}^{i}\Phi_B(a)_{jk}\Phi_B(b)_{ki}.
\end{align*}
Since the result depends only on $i,j$, we have $ab\in\mathscr U_B$. 
The last expression gives
\begin{equation}\label{pos:rank-sum-product}
\Phi_B(ab)=\Phi_B(a)\Phi_B(b).
\end{equation}
Hence, $\mathscr U_B$ is a unital $K$-subalgebra and $\Phi_B$ is a unital $K$-algebra homomorphism.

For $z\le y$ with $\rho_B(z)=j$ and $\rho_B(y)=i$, we have $\rho_B(z,y)=i-j$. 
Consequently,
\begin{align*}
\Phi_B(\mathcal I(a))_{ji}(x)
&=\sum_{\substack{z\le y\\\rho_B(z)=j}}
x^{i-j}a_{zy}(x^{-1})=x^{i-j}\Phi_B(a)_{ji}(x^{-1})
=\mathcal I(\Phi_B(a))_{ji}(x),\\
\Phi_B(\varepsilon(a))_{ji}(x)
&=(-1)^{i-j}\Phi_B(a)_{ji}(x)
=\varepsilon(\Phi_B(a))_{ji}(x).
\end{align*}
These calculations also prove that both transformed functions belong to $\mathscr U_B$. 
Thus,
\begin{equation}\label{pos:rank-sum-operations}
\Phi_B\mathcal I=\mathcal I\Phi_B,
\qquad \Phi_B\varepsilon=\varepsilon\Phi_B.
\end{equation}

Suppose $a\in\mathscr U_B$ and $a_{ss}=c$ for every $s\in B$, where $c\in K^\times$ is the same nonzero rational function for all $s$. 
Define
\begin{equation*}
u=a-c\delta.
\end{equation*}
Because $a,\delta\in\mathscr U_B$, we have $u\in\mathscr U_B$.
As an incidence function, it is explicitly given by
\begin{equation*}
u_{st}=\begin{cases}0,&s=t,\\a_{st},&s<t.\end{cases}
\end{equation*}
For $k\ge1$, the convolution power satisfies
\begin{equation*}
(u^k)_{st}=
\sum_{s=z_0<z_1<\cdots<z_k=t}
\prod_{\ell=1}^{k}u_{z_{\ell-1},z_\ell}.
\end{equation*}
Since $B$ has rank $n$, it follows that $u^{n+1}=0$.
Hence, we have
\begin{equation}\label{pos:inverse-series}
a^{-1}=\sum_{k=0}^{n}(-1)^kc^{-k-1}u^k
\in\mathscr U_B,
\quad u^0=\delta.
\end{equation}
Applying \eqref{pos:rank-sum-product} to $aa^{-1}=a^{-1}a=\delta$ gives
\begin{equation}\label{pos:rank-sum-inverse}
\Phi_B(a^{-1})=\Phi_B(a)^{-1}.
\end{equation}
In particular, if $\kappa\in\mathscr U_B$ is a kernel, then
\begin{equation*}
\kappa-x\delta=(1-x)\delta+(\kappa-\delta)
\end{equation*}
has precisely the required form, with $c=1-x$ and $u=\kappa-\delta$. 

Now assume that $B$ is weakly rank-uniform. 
Then 
\begin{equation*}
\sum_{\substack{z\le y\\\rho_B(z)=j}}\zeta_B(z,y)
=r_{i,j},
\quad \rho_B(y)=i.
\end{equation*}
Thus $\zeta_B\in\mathscr U_B$ and $\Phi_B(\zeta_B)_{ji}=r_{i,j}$. 
Writing $g_M$ for the scalar incidence function associated
with a matrix $M$, we have $\Phi_B(\zeta_B)=g_{R(B)}$.
Since $\zeta_B$ has diagonal values one, \eqref{pos:inverse-series} implies $\mu_B=\zeta_B^{-1}\in\mathscr U_B$.
Therefore
\begin{align*}
\Phi_B(\mu_B)&=g_{R(B)}^{-1},\\
\Phi_B(\chi_B)
&=\Phi_B\bigl(\zeta_B^{-1}\mathcal I(\zeta_B)\bigr)
=g_{R(B)}^{-1}\mathcal I(g_{R(B)})
=\kappa_{R(B)}.
\end{align*}
Let $v_B=\varepsilon(\mu_B)$. 
We derive the following form for the dual characteristic kernel.
\begin{align*}
\chi_B^\dagger
=\varepsilon\bigl(\mathcal I(\zeta_B^{-1}\mathcal I(\zeta_B))\bigr)
=\varepsilon\bigl(\mathcal I(\zeta_B^{-1})\zeta_B\bigr)
=\mathcal I(\varepsilon(\zeta_B^{-1}))\varepsilon(\zeta_B)
=\mathcal I(v_B)v_B^{-1}.
\end{align*}
In particular, $\mathcal I(v_B)=\chi_B^\dagger v_B$. 
Then it is not hard to check that $v_B$ is the right KLS function of $\chi_B^\dagger$.
Writing $Q(B)=DR(B)^{-1}D$, then by the proof of Theorem~\ref{mat:duality}, we have
\begin{equation}\label{pos:signed-mobius-image}
\Phi_B(v_B)=\varepsilon\bigl(g_{R(B)}^{-1}\bigr)=g_{Q(B)}.
\end{equation}
Indeed, its $(j,i)$ entry is $(-1)^{i-j}(R(B)^{-1})_{i,j}=Q(B)_{i,j}$. 
All of $\chi_B,\chi_B^\dagger,v_B$ belong to $\mathscr U_B$ by the closure properties already established. 
We now prove the two assertions separately.

\noindent \textbf{Case $1$}: 
Suppose that $P$ is weakly rank-uniform. 
Take $B=P$, and set $Q(P)=DR(P)^{-1}D$. 
Equations~\eqref{pos:rank-sum-operations} and $\Phi_P(\chi_P)=\kappa_{R(P)}$ imply
\begin{equation*}
\Phi_P(\chi_P^\dagger)
=\varepsilon\bigl(\mathcal I(\Phi_P(\chi_P))\bigr)
=\kappa_{R(P)}^\dagger.
\end{equation*}
Apply \eqref{pos:rank-sum-inverse} with $a=\chi_P^\dagger-x\delta$, whose common diagonal value is $1-x$. 
By the definition of a Chow function, we have
\begin{align*}
\Phi_P(H_{\chi_P}^*)
&=(1-x)\Phi_P\bigl((\chi_P^\dagger-x\delta)^{-1}\bigr)\\
&=(1-x)\bigl(\Phi_P(\chi_P^\dagger)-x\delta\bigr)^{-1}\\
&=(1-x)(\kappa_{R(P)}^\dagger-x\delta)^{-1}
=H_{\kappa_{R(P)}}^*.
\end{align*}
The same convention will be used for $F$.
Since $v_P$ is the right KLS function of $\chi_P^\dagger$,
\begin{align*}
\Phi_P(F_{\chi_P}^*)
=\Phi_P\bigl(H_{\chi_P}^*\mathcal I(v_P)\bigr)
=H_{\kappa_{R(P)}}^*\mathcal I(\Phi_P(v_P))
=H_{\kappa_{R(P)}}^*\mathcal I(g_{Q(P)})
=F_{\kappa_{R(P)}}^*.
\end{align*}
The last equality uses the right KLS function $g_{Q(P)}=\varepsilon(g_{R(P)}^{-1})$ of $\kappa_R^\dagger$, whose identification was proved in Theorem~\ref{mat:duality}.

It remains to recover the polynomial attached to the whole poset.
For any $a\in\mathscr U_P$, the unique elements of ranks $n$ and $0$ are $\hat1$ and $\hat0$. 
Therefore,
\begin{equation}\label{pos:extremal-entry}
\Phi_P(a)_{0n}
=\sum_{\substack{z\le\hat1\\\rho_P(z)=0}}a_{z\hat1}
=a_{\hat0\hat1}.
\end{equation}
It follows that
\begin{align*}
H_P^*
&=(H_{\chi_P}^*)_{\hat0\hat1}
=(\Phi_P(H_{\chi_P}^*))_{0n}
=\bigl(H_{\kappa_{R(P)}}^*\bigr)_{0n}
=H_n^*[R],\\
F_P^*
&=(F_{\chi_P}^*)_{\hat0\hat1}
=(\Phi_P(F_{\chi_P}^*))_{0n}
=\bigl(F_{\kappa_{R(P)}}^*\bigr)_{0n}
=F_n^*[R].
\end{align*}
Combining these identities with Theorem~\ref{mat:duality} proves~\eqref{pos:identification-equations}.

\noindent \textbf{Case $2$}:
Let $L=P^{\mathrm{op}}$. 
For an incidence function $a$ on $P$, define a function $\E a$ on $L$ by
\begin{equation*}
(\E a)_{st}=a_{ts}\quad \text{for} \ s\le_L t.
\end{equation*}
This is well-defined because $s\le_L t$ means $t\le_P s$.
For $s\le_L t$, we can obtain
\begin{align*}
\E(ab)_{st}
&=\sum_{t\le_P w\le_P s}a_{tw}b_{ws}\\
&=\sum_{s\le_L w\le_L t}(\E b)_{sw}(\E a)_{wt}
=(\E(b)\E(a))_{st}.
\end{align*}
Thus $\E$ reverses multiplication.
It is easy to verify that $\E$ fixes the unit, preserves inverses, and commutes with $\mathcal I$ and $\varepsilon$, since $\rho_L(s,t)=\rho_P(t,s)$. 
More explicitly,
$\E(a^{-1})=\E(a)^{-1}$ follows by applying $\E$ to both $aa^{-1}=\delta$ and $a^{-1}a=\delta$. 
Also $\E(\zeta_P)=\zeta_L$, and hence
\begin{equation*}
\E(\mu_P)=\mu_L,\qquad \E(v_P)=v_L.
\end{equation*}
Apply $\E$ to the dual characteristic kernel, we have
\begin{align*}
\E(\chi_P^\dagger)
=\E\bigl(\mathcal I(v_P)v_P^{-1}\bigr)
=\E(v_P^{-1})\E(\mathcal I(v_P))
=v_L^{-1}\mathcal I(v_L).
\end{align*}
Let $\kappa_L:=v_L^{-1}\mathcal I(v_L)$.
The scalar function $v_L$ is therefore the left KLS function of $\kappa_L$. 
By the definition of $H_{\chi_P}^*$ and $F_{\chi_P}^*$, we have
\begin{align*}
\E(H_{\chi_P}^*)
&=(1-x)\bigl(\E(\chi_P^\dagger)-x\delta\bigr)^{-1}
=H_{\kappa_L},\\
\E(F_{\chi_P}^*)
&=\E\bigl(H_{\chi_P}^*\mathcal I(v_P)\bigr)=\mathcal I(v_L)H_{\kappa_L}.
\end{align*}
Now assume $L$ is weakly rank-uniform and put $Q(L)=DR(L)^{-1}D$. 
By~\eqref{pos:signed-mobius-image}, we have $\Phi_L(v_L)=g_{Q(L)}$. 
Consequently,
\begin{align*}
&\Phi_L(\kappa_L)=g_{Q(L)}^{-1}\mathcal I(g_{Q(L)})=\kappa_{Q(L)},\quad
\Phi_L(\E(H_{\chi_P}^*))=H_{Q(L)},\\
&\Phi_L(\E(F_{\chi_P}^*))=\mathcal I(g_{Q(L)})H_{Q(L)}=G_{Q(L)}.
\end{align*}
Since $\hat0_L=\hat1_P$ and $\hat1_L=\hat0_P$, applying~\eqref{pos:extremal-entry} to $L$ gives
\begin{align*}
H_n[Q(L)]
&=(\E(H_{\chi_P}^*))_{\hat0_L\hat1_L}
=(H_{\chi_P}^*)_{\hat0_P\hat1_P}=H_P^*,\\
G_n[Q(L)]
&=(\E(F_{\chi_P}^*))_{\hat0_L\hat1_L}
=(F_{\chi_P}^*)_{\hat0_P\hat1_P}=F_P^*.
\end{align*}
This proves \eqref{pos:op-identification}.
This completes the proof.
\end{proof}

Combining Proposition~\ref{pos:identification} with the interlacing properties
of matrix Chow polynomials established in Section~\ref{sec:matrix},
we obtain the following main result.

\begin{thm}\label{pos:main}
Let $P$ be a finite bounded weakly ranked poset of positive rank $n$ such that $P$ or $P^{\mathrm{op}}$ is a TN-poset. 
Its dual Chow polynomial and dual right augmented Chow polynomial are real-rooted and $H_P^*\preceq F_P^*$.
\end{thm}

\begin{proof}
Suppose first that $P$ is a TN-poset. 
By definition, $R(P)$ is a unit lower triangular TN matrix. 
Proposition~\ref{pos:identification} gives
\begin{equation*}
H_P^*=H_n^*[R(P)],\qquad F_P^*=F_n^*[R(P)].
\end{equation*}
Theorem~\ref{mat:main} therefore yields the real-rootedness and interlacing properties.

Suppose next that $L=P^{\mathrm{op}}$ is a TN-poset. 
Put $Q(L)=DR(L)^{-1}D$. 
Lemma~\ref{mat:complement} shows that $Q(L)$ is TN. 
By the second part of Proposition~\ref{pos:identification},
\begin{equation*}
H_P^*=H_n[Q(L)],\qquad F_P^*=G_n[Q(L)].
\end{equation*}
The ordinary matrix results in Lemma~\ref{pre:bv} give real-rootedness of $H_n[Q(L)]$ and $G_n[Q(L)]$. 
Lemma~\ref{mat:ordinary-pair} gives $H_n[Q(L)]\preceq G_n[Q(L)]$, and hence $H_P^*\preceq F_P^*$.
\end{proof}

%==============================================
\section{Applications}
\label{sec:applications}
%==============================================
In this section, we present several applications of the results
established in the preceding two sections.
Recall that a matroid is called a~\emph{perfect matroid design} if any two flats of the same rank have the same cardinality (see~\cite{Deza92}).
Standard examples include uniform matroids, projective and affine geometries over finite fields, and their truncations.
For further background on these classes of matroids, we refer the reader to~\cite{Oxley}.
In particular, Boolean lattices and lattices of linear and affine subspaces over finite fields arise as lattices of flats of perfect matroid designs.

Another important family is that of Dowling lattices, introduced by Dowling~\cite{Dowling} for finite groups.
In particular, the Dowling lattices associated with the trivial group and the cyclic group of order two are precisely the partition lattices of types~A and~B, respectively.
Other important examples include the face lattices of simplicial and cubical polytopes (see~\cite{Ziegler,Adin}).

By the results of Br\"and\'en and Leite~\cite{BL24,BL25} (see also~\cite[Section~6]{BV}), the lattices of flats of perfect matroid designs, the dual of Dowling lattices, and the face lattices of simplicial and cubical polytopes are all TN-posets.
As an immediate consequence of Theorem~\ref{pos:main}, we obtain the following corollary.

\begin{coro}\label{cor:classical-posets}
Let $P$ be one of the following posets:
\begin{enumerate}
\item the lattice of flats of a perfect matroid design;
\item the Dowling lattice;
\item the face lattice of a simplicial or cubical convex polytope;
\end{enumerate}
Then both the dual Chow polynomial $H_P^*(x)$ and the dual right augmented Chow polynomial $F_P^*(x)$ are real-rooted.
Moreover, $H_P^*(x)\preceq F_P^*(x)$.
\end{coro}

%=================================================
\section*{Declaration of AI usage}
%=================================================
During the preparation of this manuscript, the authors used generative AI tools to assist in exploring possible approaches, checking technical details, and improving the exposition. 
The authors verified the mathematical arguments, computations, proofs, and results and take full responsibility for the content of this manuscript.
%=================================================


\begin{thebibliography}{99}

\bibitem{Adin}
R.M. Adin, 
{\it A new cubical $h$-vector}, Discrete Math. {\bf 157} (1996), no.~1-3, 3--14.

\bibitem{AHK}
K.A. Adiprasito, J. Huh and E. Katz, 
{\it Hodge theory for combinatorial geometries}, Ann. of Math. (2) {\bf 188} (2018), no.~2, 381--452.

\bibitem{Ath18}
C.A. Athanasiadis, 
{\it Gamma-positivity in combinatorics and geometry}, 
S\'em. Lothar. Combin. {\bf 77} (2018), Art. B77i, 64 pp.

\bibitem{BHM}
T. Braden, J. Huh, J.P. Matherne, N. Proudfoot and B. Wang, 
{\it A semi-small decomposition of the Chow ring of a matroid}, Adv. Math. {\bf 409} (2022), Paper No. 108646, 49 pp.

\bibitem{Bra15}
P. Br{\"a}nd{\'e}n,
{\it Unimodality, log-concavity, real-rootedness and beyond},
Handbook of enumerative combinatorics. 
CRC Press, Boca Raton, FL, 2015, pp. 437--483.

\bibitem{BV26}
P. Br\"and\'en and L. Vecchi, 
{\it Chow polynomials of uniform matroids are real-rooted}, Comb. Theory {\bf 6} (2026), no.~1, Paper No. 15, 11 pp.

\bibitem{BV}
P. Br\"and\'en and L. Vecchi,
{\it Chow polynomials of totally nonnegative matrices and posets},
arXiv:2509.17852v3, 2025.

\bibitem{BL25}
P. Br\"and\'en and L.S.M. Leite, 
{\it On chain polynomials of geometric lattices}, Algebr. Comb. {\bf 9} (2026), no.~5, 1405--1424.

\bibitem{BL24}
P. Br\"and\'en and L.S.M. Leite, 
{\it Totally nonnegative matrices, chain enumeration and zeros of polynomials}, Adv. Math. {\bf 487} (2026), Paper No. 110760, 41 pp.

\bibitem{CFH}
G. Caiolo, L. Ferroni, and E. Hoster,
{\it Dual Chow polynomials of matroids and posets},
arXiv:2605.28474v1, 2026.

\bibitem{CFL25}
B. Coron, L. Ferroni, and S. Li,
{\it Chow polynomials of rank-uniform labeled posets},
arXiv:2511.13819, 2025.

\bibitem{Deza92}
M.-M. Deza, 
{\it Perfect matroid designs}, in {\it Matroid applications}, 54--72, Encyclopedia Math. Appl., 40, Cambridge Univ. Press, Cambridge, 1992.

\bibitem{Dowling}
T.A. Dowling, 
{\it A class of geometric lattices based on finite groups}, J. Combinatorial Theory Ser. B {\bf 14} (1973), 61--86.

\bibitem{FY}
E.M. Feichtner and S. Yuzvinsky, 
{\it Chow rings of toric varieties defined by atomic lattices}, Invent. Math. {\bf 155} (2004), no.~3, 515--536.

\bibitem{FMV}
L. Ferroni, J.P. Matherne, and L. Vecchi,
{\it Chow functions for partially ordered sets},
arXiv:2411.04070v3, 2026.

\bibitem{HS26}
E. Hoster and C. Stump, 
{\it Chow polynomials of simplicial posets with positive $h$-vector are real-rooted}, S\'em. Lothar. Combin. {\bf 95B} (2026), Paper No. 69, 12 pp.

\bibitem{LWX}
Y. Liu, L. Wang, and Q. Xiao,
{\it Real-rootedness of dual Chow polynomials of paving matroids}, arXiv:2611.40956, 2026.

\bibitem{Oxley}
J. Oxley,
{\it Matroid Theory},
second edition,
Oxford University Press, Oxford, 2011.

\bibitem{Pinkus10}
A. Pinkus,
{\it Totally Positive Matrices},
Cambridge Tracts in Mathematics, vol.~181,
Cambridge University Press, Cambridge, 2010.

\bibitem{Pro18}
N.J. Proudfoot, 
{\it The algebraic geometry of Kazhdan-Lusztig-Stanley polynomials}, EMS Surv. Math. Sci. {\bf 5} (2018), no.~1-2, 99--127.

\bibitem{Sta92}
R.P. Stanley, 
{\it Subdivisions and local $h$-vectors}, J. Amer. Math. Soc. {\bf 5} (1992), no.~4, 805--851.

\bibitem{Stanley}
R.P. Stanley,
{\it Enumerative Combinatorics, Volume 1},
second edition, Cambridge Studies in Advanced Mathematics, vol.~49,
Cambridge University Press, Cambridge, 2012.

\bibitem{Wan92}
D.G. Wagner,
{\it Total positivity of Hadamard products}, J. Math. Anal. Appl. {\bf 163} (1992), no.~2, 459--483.

\bibitem{Ziegler}
G.M. Ziegler,
{\it Lectures on Polytopes},
Graduate Texts in Mathematics, vol.~152,
Springer-Verlag, New York, 1995.

\end{thebibliography}
\end{document}